\documentclass[12pt,reqno]{article}

\usepackage[T1]{fontenc}
\usepackage{lmodern,amsmath,amssymb,amsthm,mathtools,microtype}
\usepackage[a4paper,textwidth=150mm,textheight=232mm,centering]{geometry}
\usepackage{enumerate}
\usepackage{comment}
\usepackage{xcolor}
\usepackage[colorlinks=true,pagebackref]{hyperref}
\hypersetup{pdftitle={General linear groups over Leavitt path algebras: Normal structure and isomorphisms}, pdfauthor={Raimund Preusser}}

\newtheorem{theorem}{Theorem}[section]
\newtheorem{proposition}[theorem]{Proposition}
\newtheorem{lemma}[theorem]{Lemma}
\newtheorem{corollary}[theorem]{Corollary}
\theoremstyle{definition}

\newtheorem{definition}[theorem]{Definition}
\newtheorem{remark}[theorem]{Remark}

\newcommand{\GL}{\operatorname{GL}}
\newcommand{\E}{\operatorname{E}}
\newcommand{\Cgr}{\operatorname{C}}
\newcommand{\Z}{\operatorname{Z}}
\newcommand{\sr}{\operatorname{sr}}
\newcommand{\id}{\mathbf{1}}

\newcommand{\F}{\mathbb F}

\newcommand{\ideal}{\mathrel{\trianglelefteq}}
\newcommand{\reg}{\operatorname{reg}}

\title{General linear groups over Leavitt path algebras: Normal structure and isomorphisms}
\author{Raimund Preusser}
\date{}
\AtEndDocument{\bigskip{\footnotesize%
  \textsc{School of Mathematics and Statistics, Nanjing University of Information Science and Technology, Nanjing, China} \par  
  \textit{E-mail address:} \texttt{raimund.preusser@gmx.de} \par
}}

\begin{document}

\maketitle

\begin{abstract}
Let $L=L_K(E)$ be a unital Leavitt path algebra, where $K$ is a field
and $E$ is a directed graph. We prove that the normal structure of the general linear group $\GL_n(L)$ is standard for $n\ge3$. In particular, the subgroups of $\GL_n(L)$ normalised by $\E_n(L)$ admit a sandwich
classification. Moreover, for any other unital Leavitt path algebra $L'=L_{K'}(E')$ we describe the isomorphisms $\GL_n(L)\to\GL_{n'}(L')$ under the assumption that either $n,n'\ge2$ and $\max(n,n')\ge4$, or $n=n'=3$ and
$2$ is invertible in both $K$ and $K'$. It follows from this description that two unital Leavitt path algebras not having the IBN property are isomorphic if and only if their unit groups are isomorphic.
\end{abstract}
\let\thefootnote\relax
\let\thefootnote\relax
\enlargethispage{2pt}

\section{Introduction}
The study of the normal structure of classical groups goes back to
Galois, who stated in his 1832 letter to Chevalier that, in modern
notation, $\mathrm{PSL}_2(\mathbb F_p)$ is simple for every prime
$p>3$ \cite{Galois}. In his 1870 \emph{Traité}, Jordan stated the
corresponding simplicity theorem for $\mathrm{PSL}_n(\mathbb F_p)$
for every $n\ge3$ and every prime $p$ \cite[pp.~99--109]{Jordan}.
In 1901, Dickson extended Jordan's theorem to arbitrary fields \cite[pp.~366--367]{Dickson1901}. 
It follows from this result that the normal subgroups of $\GL_n(K)$, where $K$ is a field and $n\geq 3$,
are precisely the subgroups of $\Z(\GL_n(K))$ and the overgroups of
$\mathrm{SL}_n(K)$. For further historical background, see the introduction in
\cite{BakPreusser}.

Let $R$ be an associative ring with identity and let $n\ge2$. The \emph{elementary subgroup} $\E_n(R)$ of $\GL_n(R)$ is generated by the \emph{elementary transvections} $t_{ij}(a)=\id_n+ae_{ij}$, where $a\in R$, $i\ne j$, and $e_{ij}$ is the $(i,j)$ matrix unit. For a two-sided ideal $I$ of $R$, the transvections $t_{ij}(a)$ with $a\in I$ generate the \emph{preelementary subgroup of level $I$}, denoted by $\E_n(I)$. Its normal closure in $\E_n(R)$ is the \emph{elementary subgroup of level $I$}, denoted by $\E_n(R,I)$. Let $\rho_I:\GL_n(R)\to\GL_n(R/I)$ be the group homomorphism induced by the canonical ring homomorphism $R\to R/I$. The kernel $\GL_n(R,I)$ of $\rho_I$ is the \emph{principal congruence subgroup
of level $I$}. The inverse image $\Cgr_n(R,I)$ of the center of $\GL_n(R/I)$
under $\rho_I$ is the \emph{full congruence subgroup of level $I$}.

Following \cite[\S1.6]{Stepanov}, we say that $\GL_n(R)$ has \emph{standard normal structure} if the conditions (A)-(C) below hold.
\begin{enumerate}[(A)]
\item The elementary subgroup $\E_n(R)$ is normal in $\GL_n(R)$.
\item For every two-sided ideal $I$ of $R$, the \textit{standard commutator formula} holds:
\[
 [\GL_n(R,I),\E_n(R)]=\E_n(R,I)
\]
\item For every subgroup $H\leq\GL_n(R)$ normalised by $\E_n(R)$ there is a unique two-sided ideal $I\ideal R$, called the \textit{level} of $H$, such that
\begin{equation}\label{eq:sand}
 \E_n(R,I)\leq H\leq\Cgr_n(R,I).
\end{equation}
\end{enumerate}
If $n\ge3$, then conditions (A) and (B) imply that every subgroup $H$
satisfying \eqref{eq:sand} is normalised by $\E_n(R)$
\cite[(1.7)]{Stepanov}. Thus, if $n\geq 3$ and $\GL_n(R)$ has standard normal structure, then a subgroup $H\leq \GL_n(R)$ is normalised by $E_n(R)$ if and only if \eqref{eq:sand} holds for some ideal $I\ideal R$, which is uniquely determined. This classification of the $\E_n(R)$-normal subgroups of $\GL_n(R)$ is known as \emph{sandwich classification}.

If $R$ is commutative, then the groups $\GL_n(R)~(n\geq 3)$ have standard normal structure  \cite{Golubchik, Suslin, Vaserstein1981,Wilson}. The restriction $n\geq3$ is essential: for every field $K$, the elementary subgroup $\E_2(K[x,y])$ fails to be normal in $\GL_2(K[x,y])$
\cite[Example~5.7(c)]{BlunckHavlicek}. General linear groups over noncommutative rings can have a nonstandard normal structure even if the rank is $\geq 3$ \cite[\S10]{Gerasimov}. 

Leavitt path algebras are algebras associated to directed graphs. They were introduced by Abrams and Aranda Pino \cite{AA} and independently by Ara, Moreno and Pardo \cite{AMP}. The definition of a Leavitt path algebra was inspired by Leavitt's universal algebras $L(1,n)$ of module type $(1,n)$, and by the graph $C^*$-algebras. The field of Leavitt path algebras is a very active research area and has connections to functional analysis, symbolic dynamics, K-theory and noncommutative geometry. We refer the reader to the book \cite{lpabook} for more information about these algebras.

Let $L=L_K(E)$ be a unital Leavitt path algebra where $K$ is a field and $E$ a directed graph. Our main result, Theorem \ref{th:main}, asserts that the groups $\GL_n(L)~(n\geq 3)$ have a standard normal structure. Below we describe how this result is obtained.

Suppose first that $E$ is finite. If $L$ has no
purely infinite simple quotient, then Ara and Pardo's bound
$\sr(L)\leq 2$ \cite{AP} allows us to apply Bass's theorem
\cite{Bass}. For the remaining finite graphs, let $J$ be the intersection of the
kernels of all surjections from $L$ onto purely infinite simple
rings. We show that $\sr(J)\leq 2$ and that $L/J$ is a finite
product of purely infinite simple rings and hence is an exchange ring
\cite{Ara}. The general linear groups over $L/J$ therefore have
standard normal structure in every rank $n\geq 3$ by \cite{Exchange}. Stepanov's
lifting theorem \cite[Theorem~4.6]{Stepanov} yields the same conclusion
for $L$. For an arbitrary unital Leavitt path algebra $L$, we use the fact that $L$ is
a directed union of subalgebras containing $1_L$, each of which is isomorphic to
the Leavitt path algebra of a finite graph.

Moreover, we combine results of Golubchik \cite{GolAut} and of
Golubchik and Mikhalev \cite{GM} with the normality of the elementary
subgroups to describe isomorphisms between general linear groups over
unital Leavitt path algebras (Theorem~\ref{cor:auto}). Under the
hypotheses of this theorem, it follows that two such groups are
isomorphic if and only if the corresponding matrix rings are isomorphic
(Corollary~\ref{cor:matrix-rings}). Finally, among the unital Leavitt path
algebras that do not have the IBN property, the group of units
determines the algebra up to ring isomorphism
(Corollary~\ref{cor:module-type}).

\section{Preliminaries}
\subsection{Rings and algebras}
All rings and algebras are associative. Ideal means two-sided ideal unless otherwise stated. A ring is \emph{simple} if it is nonzero and its only ideals are the zero ideal and the ring itself. A ring $R$ is \textit{purely infinite simple} if it is simple and every nonzero one-sided ideal of $R$ contains an idempotent $e$ such that the left \(R\)-module $Re$ is isomorphic to a proper direct summand of itself. A unital ring $R$ is an \textit{exchange ring} if for every $a\in R$ there is an idempotent $e\in aR$ with $1-e\in(1-a)R$.

\begin{lemma}\label{lem:extend}
Let $R$ and $S$ be unital rings and $J$ an ideal of $R$. Then every surjective ring homomorphism $\phi:J\to S$ extends
to a surjective unital ring homomorphism $R\to S$.
\end{lemma}
\begin{proof}
Choose an $a\in J$ with $\phi(a)=1$. Clearly the map $\widetilde\phi:R\to S$ defined by $\widetilde \phi(b)=\phi(ab)$ is additive, sends $1$ to $1$, and extends $\phi$. For every $b\in R$ we have $\phi(ab)=\phi(aba)=\phi(ba)$. Thus $\widetilde\phi$ is also multiplicative:
\[
 \widetilde \phi(bc)=\phi(abc)=\phi(abc)\phi(a)=\phi(abca)=\phi(ab)\phi(ca)=\phi(ab)\phi(ac)=\widetilde \phi(b)\widetilde \phi(c).
\]
\end{proof}

We define the \textit{stable rank} $\sr(R)$ of a ring $R$ as in
\cite[Definition~4.4.1]{lpabook}.

\begin{lemma}\label{lem:relative-stable-rank}
Let $J$ be an ideal of a unital ring $R$. Then
\[
  \sr(J)=\sr(R,J),
\]
where the right-hand side is defined as in
\cite[(1.12)--(1.13)]{Stepanov}.
\end{lemma}

\begin{proof}
By \cite[Theorem~2]{Vaserstein1971}, we may compute $\sr(J)$ using
rows. By the row version of \cite[Lemma~4.4.2]{lpabook}, a row over
$R$ is $J$-unimodular in the sense of \cite{Stepanov} if and only if it is $J$-unimodular in the sense of \cite{lpabook}. Since $J\subseteq R$, we have $\sr(R,J)\leq\sr(J)$.

If $\sr(R,J)=\infty$, the inequality above gives $\sr(J)=\infty$.
Suppose now that $\sr(R,J)=d<\infty$, and let $a=(a_1,\ldots,a_{d+1})$ be a $J$-unimodular row. Choose a column $b\equiv(1,0,\ldots,0)^t\pmod J$ such that $ab=1$. The row $
  (a_1,\ldots,a_d,a_{d+1}b_{d+1})$ is still congruent to $(1,0,\ldots,0)$ modulo $J$ and has right
inverse $(b_1,\ldots,b_d,1)^t$. Since $\sr(R,J)=d$, there are $\lambda_1,\ldots,\lambda_d\in R$ such that the row $(a_1+a_{d+1}b_{d+1}\lambda_1,\dots,a_d+a_{d+1}b_{d+1}\lambda_d)$
is $J$-unimodular. Since $b_{d+1}\in J$, it follows that $\sr(J)\leq d$.
\end{proof}

\subsection{Leavitt path algebras}
A {\it (directed) graph} is a quadruple $E=(E^0,E^1,r,s)$ where $E^0$ and $E^1$ are sets and $r,s:E^1\rightarrow E^0$ maps. The elements of $E^0$ are called {\it vertices} and the elements of $E^1$ {\it edges}. 
A vertex $v$ is called a {\it sink} if $|s^{-1}(v)|=0$, an {\it infinite emitter} if $|s^{-1}(v)|=\infty$, and {\it regular} if $0<|s^{-1}(v)|<\infty$. We denote the subset of $E^0$ consisting of all regular vertices by $E^0_{\reg}$. The graph $E$ is called {\it finite} if $E^0$ and $E^1$ are finite sets, and \textit{row-finite} if there are no infinite emitters.

\begin{definition}\label{def:lpa}
Let $K$ be a field and $E$ a graph. The $K$-algebra $L_K(E)$ presented by the generating set $\{v,e,e^*\mid v\in E^0,e\in E^1\}$ and the relations
\begin{enumerate}[(i)]
\medskip
\item $uv=\delta_{uv}u\quad(u,v\in E^0)$,
\medskip
\item $s(e)e=e=er(e),~r(e)e^*=e^*=e^*s(e)\quad(e\in E^1)$,
\medskip
\item $e^*f= \delta_{ef}r(e)\quad(e,f\in E^1)$,
\medskip
\item $\sum_{e\in s^{-1}(v)}ee^*= v\quad(v\in E_{\reg}^0)$
\medskip
\end{enumerate}
is called the {\it Leavitt path algebra} of $E$. 
\end{definition}

The algebra $L_K(E)$ is unital if and only if $E^0$ is finite, with identity $\sum_{v\in E^0}v$ \cite[Lemma~1.2.12]{lpabook}. 

\section{\texorpdfstring{Normal structure of $\GL_n(L_K(E))$}{Normal structure of GLn(LK(E))}}\label{sec:finite}
Throughout this section, $L=L_K(E)$ denotes a Leavitt path algebra, where $K$ is a field and $E$ a graph.

\begin{proposition}\label{prop:kernel}
Suppose that $E$ is finite. Let $J$ be the intersection of the kernels of all surjective ring homomorphisms from $L$ onto purely infinite simple rings, with the convention that $J=L$ if
there are no such homomorphisms. Then $\sr(J)\le 2$ and $L/J$ is a finite product of purely infinite
simple rings. 
\end{proposition}

\begin{proof}
Each such kernel $P$ is maximal and hence graded by
\cite[Proposition~4.4.11]{lpabook}. Hence $P$ is determined by $P\cap E^0$
\cite[Theorem~2.5.9]{lpabook}. Since $E^0$ is finite, there are only
finitely many distinct kernels $P_1,\ldots,P_t$. If $t=0$, then
$J=L$. Otherwise the $P_i$ are pairwise comaximal, i.e. $P_i+P_j=L$ if $i\neq j$. It follows from the Chinese
remainder theorem that
\[
  L/J\cong\prod_{i=1}^t L/P_i.
\]

It remains to prove that $\sr(J)\le 2$. The bound is immediate if
$J=0$, so suppose that $J\ne 0$. If there were a surjective ring homomorphism
$\phi:J\to S$ onto a unital purely infinite simple ring, then
Lemma~\ref{lem:extend} would extend $\phi$ to a surjective ring homomorphism
$\widetilde\phi:L\to S$. By the definition of $J$, we would have
$J\subseteq\ker\widetilde\phi$, contradicting the surjectivity of
$\phi$. Thus $J$ has no unital purely infinite simple quotient.
By \cite[Definition~2.5.16 and Theorem~2.5.19]{lpabook}, $J$ is isomorphic to the Leavitt path algebra of a row-finite graph. Thus $\sr(J)\le 2$
by \cite[Corollary~4.4.12 and Theorem~4.4.19]{lpabook}.
\end{proof}

\begin{corollary}\label{cor:finite}
Suppose that $E$ is finite and $n\ge3$. Then $\GL_n(L)$ has standard normal structure.
\end{corollary}
\begin{proof}
Let $J$ be as in Proposition~\ref{prop:kernel}. Then the quotient $L/J$
is an exchange ring by \cite[Theorem~3.3.2]{lpabook} and closure under finite products. It follows from \cite[Theorems~1.1--1.3]{Exchange} that $\GL_n(L/J)$ has standard normal structure. By Lemma~\ref{lem:relative-stable-rank} and
Proposition~\ref{prop:kernel}, we have
$\sr(L,J)=\sr(J)\leq 2\leq n-1$. Stepanov's lifting theorem
\cite[Theorem~4.6]{Stepanov} therefore yields that $\GL_n(L)$ has standard normal
structure.
\end{proof}

Let $R$ be a unital ring, let $n\geq 3$, and let $H\leq\GL_n(R)$
be normalised by $\E_n(R)$. Set
\[
  I(H)=\{a\in R\mid t_{ij}(a)\in H \text{ for some }i\ne j\}.
\]
It follows from the standard relations of elementary transvections \cite[Lemma~3.3]{Exchange} that $I(H)$ is an ideal of $R$. Clearly $I(H)$
is maximal with the property $\E_n(R,I(H))\leq H$. Moreover, if
$H\leq\Cgr_n(R,J)$, then $I(H)\subseteq J$. Indeed, for $a\in I(H)$ choose pairwise distinct $i,j,k$ such that $t_{ij}(a)\in H$. Then the commutator $[t_{ij}(a),t_{jk}(1)]=t_{ik}(a)$ is trivial modulo $J$,
and hence $a\in J$. Thus any ideal $J$ satisfying $\E_n(R,J)\leq H\leq\Cgr_n(R,J)$ equals $I(H)$.

\begin{theorem}\label{th:main}
Suppose that $L=L_K(E)$ is unital and $n\geq 3$. Then $\GL_n(L)$ has standard normal structure.
\end{theorem}
\begin{proof}
By \cite[Corollary~1.6.11]{lpabook}, $L$ is a directed union of
subalgebras $L_i$, each of which is isomorphic to the Leavitt path algebra of a finite graph. Those containing
$1_L$ are cofinal, and we restrict to these. For $I\ideal L$, set
$I_i=I\cap L_i$. Then
\begin{equation*}\label{eq_limit}
  \GL_n(L,I)=\bigcup_i\GL_n(L_i,I_i),\qquad
  \E_n(L,I)=\bigcup_i\E_n(L_i,I_i).
\end{equation*}
Taking $I=L$ gives the corresponding equalities for the absolute groups.
Conditions~(A) and~(B) now follow from Corollary~\ref{cor:finite} by
computing conjugates and commutators in a common $L_i$.

For (C), let $H\leq\GL_n(L)$ be normalised by $\E_n(L)$ and set $I=I(H)$. By the paragraph right  before Theorem \ref{th:main} we have $\E_n(L,I)\leq H$ and $I$ is the only possible level of $H$. It remains to show that $H\leq\Cgr_n(L,I)$. For each $i$, the subgroup $H_i=H\cap\GL_n(L_i)$ is normalised by
$\E_n(L_i)$. By Corollary~\ref{cor:finite}, the level of $H_i$ is
$I(H_i)=I\cap L_i=I_i$. Hence $H_i\leq\Cgr_n(L_i,I_i)$. Let $h\in H$ and
$g\in\GL_n(L/I)$. Since $L/I$ is the directed union of the $L_i/I_i$,
we can choose $i$ such that $h\in H_i$ and the entries of both $g$ and
$g^{-1}$ lie in $L_i/I_i$. The image of $h$ is central in
$\GL_n(L_i/I_i)$ and hence commutes with $g$. Thus $H\leq\Cgr_n(L,I)$,
as required.
\end{proof}

\begin{corollary}\label{cor:simple}
Suppose that $L=L_K(E)$ is unital and simple, and that $n\ge3$. Then the subgroups of $\GL_n(L)$ normalised by $\E_n(L)$ are precisely the subgroups of $K^\times\id_n$ and the overgroups of $\E_n(L)$. In particular, $\E_n(L)/\Z(\E_n(L))$ is a simple group.
\end{corollary}
\begin{proof}
Since $L$ is simple, the only levels of $\E_n(L)$-normal subgroups are $0$ and $L$. In the sandwich corresponding to the level $0$, the smallest group is $\{\id_n\}$ and the largest group is $K^\times\id_n$, by \cite[Theorem~3.3]{Nam}. In the sandwich corresponding to the level $L$, the smallest group is $\E_n(L)$ and the largest group is $\GL_n(L)$.
\end{proof}

\begin{remark}
Suppose that $L$ is a simple unital Leavitt path algebra over $\F_2$. Since $\F_2^\times=\{1\}$, Corollary~\ref{cor:simple}
implies that $\E_n(L)$ is simple for all $n\geq 3$. For $L_2=L_{\F_2}(1,2)$, Khanh
proved that $\E_n(L_2)=\GL_n(L_2)$ for all $n\geq 2$ \cite[Lemma~5.3]{Khanh}.
It follows that all general linear groups over $L_2$, including the group of units $\GL_1(L_2)$, are simple (note that all these groups are isomorphic).
\end{remark}

\section{Isomorphisms between $\GL_n(L)$ and $\GL_{n'}(L')$}

\begin{theorem}\label{cor:auto}
Let $L=L_K(E)$ and $L'=L_{K'}(E')$ be unital Leavitt path algebras.
Suppose that either $n,n'\ge2$ and $\max(n,n')\ge4$, or $n=n'=3$ and
$2$ is invertible in both $K$ and $K'$. Set $A=M_n(L)$, $A'=M_{n'}(L')$,
$G=\GL_n(L)$ and $G'=\GL_{n'}(L')$. Then for every group isomorphism
$\varphi:G\to G'$ there exist central idempotents $u\in A$ and $u'\in A'$, a ring isomorphism
$\alpha:uA\to u'A'$, a ring anti-isomorphism
$\beta:(1-u)A\to(1-u')A'$ and a group homomorphism
$\chi:G\to\Z(G')$ such that
\[
  \varphi(g)=\chi(g)\bigl(\alpha(ug)+\beta((1-u)g^{-1})\bigr)
  \qquad(g\in G).
\]
\end{theorem}
\begin{proof}
Let $\varphi:G\to G'$ be a group isomorphism. If one of the algebras $L$ and $L'$ is zero, the other one is also zero, since $t_{12}(1)\neq \mathbf{1}$ over any nonzero ring. The assertion is then immediate.

Suppose first that $n\ge4$ and $n'\geq 2$, or $n=n'=3$ and $2$ is invertible in both fields.
If $n\ge4$ and $n'\geq 2$, Golubchik's theorem \cite{GolAut}, in the form stated in
\cite[Theorem~1]{ABM}, yields $u,u',\alpha,\beta$ as above such that
\[
  \varphi(x)=\alpha(ux)+\beta((1-u)x^{-1})
  \qquad(x\in\E_n(L)).
\]
If $n=n'=3$ and $2$ is invertible in both fields, then the same formula follows from
\cite[pp.~61--62]{GM}. Indeed, the central character in their theorem
is trivial on $\E_n(L)$ because $\E_n(L)$ is perfect.

Define $\theta:G\to G'$ by
\[
  \theta(g)=\alpha(ug)+\beta((1-u)g^{-1}).
\]
Since $\alpha$ is a ring isomorphism and $\beta$ a ring anti-isomorphism,
$\theta$ is a group isomorphism. Moreover, $\theta$ and $\varphi$ coincide on
$\E_n(L)$, so $\delta=\theta^{-1}\circ\varphi$ fixes $\E_n(L)$ pointwise.
For $g\in G$ and $x\in\E_n(L)$, normality of $\E_n(L)$ in $G$
(Theorem~\ref{th:main}) yields
\[
  \delta(g)x\delta(g)^{-1}=\delta(gxg^{-1})=gxg^{-1}.
\]
Thus $c(g)=g^{-1}\delta(g)$ centralises $\E_n(L)$. Commuting with
all $t_{ij}(1)$ forces $c(g)$ to be scalar, and commuting with
all $t_{12}(a)$, $a\in L$, forces its diagonal entry to be central.
Hence $c(g)\in\Z(G)$. For $g,h\in G$ we have
\[
  c(gh)=h^{-1}g^{-1}\delta(g)\delta(h)=h^{-1}c(g)\delta(h)=c(g)h^{-1}\delta(h)=c(g)c(h).
\]
Thus $\chi=\theta\circ c:G\to\Z(G')$ is a homomorphism, and
$\varphi(g)=\theta(gc(g))=\chi(g)\theta(g)$.

Suppose now that $n\geq 2$ and $n'\ge4$. Applying the case just
proved to $\varphi^{-1}$ yields
$\varphi^{-1}(h)=\eta(h)\sigma(h)$ for $h\in G'$, where
$\eta:G'\to\Z(G)$ is a homomorphism and $\sigma:G'\to G$ is induced
by the two ring maps, with inversion on the anti-isomorphic summand.
Taking $h=\varphi(g)$ yields
\[
  \varphi(g)=\sigma^{-1}\bigl(\eta(\varphi(g))^{-1}\bigr)\,\sigma^{-1}(g).
\]
The first factor defines a homomorphism $G\to\Z(G')$.
The map $\sigma^{-1}$ is induced by the inverse ring maps, again with
inversion on the anti-isomorphic summand. This proves the assertion.
\end{proof}

\begin{corollary}\label{cor:matrix-rings}
Let $L,L',n,n'$ satisfy the hypotheses of Theorem~\ref{cor:auto}.
Then $\GL_n(L)$ and $\GL_{n'}(L')$ are isomorphic as groups if and only if
$M_n(L)$ and $M_{n'}(L')$ are isomorphic as rings.
\end{corollary}
\begin{proof}
A ring isomorphism restricts to an isomorphism of the unit groups.
Conversely, suppose that the groups are isomorphic, and let
$A,A',u,u',\alpha,\beta$ be as in Theorem~\ref{cor:auto}.
Since $1-u'$ is a central idempotent in $A'=M_{n'}(L')$, we have
$1-u'=d\id_{n'}$ for a central idempotent $d\in L'$. The ideal $dL'$ is graded by
\cite[Corollary~2.9.11]{lpabook} and therefore is invariant under the
involution $*$ of $L'$ by \cite[Corollary~2.4.10]{lpabook}.
Thus the matrix adjoint $X=(x_{ij})\mapsto X^*=(x_{ji}^*)$ restricts
to an involution of $(1-u')A'=M_{n'}(dL')$. Composing it with
$\beta$ yields a ring isomorphism from $(1-u)A$ to $(1-u')A'$.
Together with $\alpha$ this yields the ring isomorphism
\[
  A\longrightarrow A',\qquad a\longmapsto\alpha(ua)+\beta((1-u)a)^*.
\]
\end{proof}

\begin{corollary}\label{cor:module-type}
Let $L=L_K(E)$ and $L'=L_{K'}(E')$ be unital Leavitt path algebras
of module types $(1,p)$ and $(1,q)$, respectively, where $p,q\ge2$.
Let $n,n'\ge1$. Suppose that there is a positive integer $r$ such that
\[
  nr\equiv1\pmod{p-1},\qquad n'r\equiv1\pmod{q-1}.
\]
Then $L$ and $L'$ are isomorphic as rings if and only if $\GL_n(L)$
and $\GL_{n'}(L')$ are isomorphic as groups. In particular, $L\cong L'$
if and only if $L^\times\cong(L')^\times$.
\end{corollary}
\begin{proof}
Since $L$ has module type $(1,p)$, we have $L\cong L^p$ as right
$L$-modules \cite[\S1.1]{lpabook}. It follows that
$L^a\cong L^{a+p-1}$ for every $a\ge1$. Thus $L^a\cong L^b$ whenever
$a,b\ge1$ and $a\equiv b\pmod{p-1}$. Taking endomorphism rings yields
$M_a(L)\cong M_b(L)$. The same argument applies to $L'$ with period $q-1$.

Suppose that $\GL_n(L)\cong\GL_{n'}(L')$. Choose $N,M\ge4$ with
$N\equiv n\pmod{p-1}$ and $M\equiv n'\pmod{q-1}$. By the preceding
paragraph, $M_N(L)\cong M_n(L)$ and $M_M(L')\cong M_{n'}(L')$, so
$\GL_N(L)\cong\GL_M(L')$. It follows from Corollary~\ref{cor:matrix-rings} that
$M_N(L)\cong M_M(L')$, and hence $M_n(L)\cong M_{n'}(L')$. Applying
$M_r(-)$ to the latter isomorphism and using the two congruences in
the statement, we obtain
\[
  L\cong M_{nr}(L)\cong M_{n'r}(L')\cong L'.
\]

Conversely, suppose that $L\cong L'$. Isomorphic rings have the same
module type, so $p=q$. Since $nr\equiv n'r\equiv1\pmod{p-1}$, we have
$n\equiv n'\pmod{p-1}$. Hence $M_n(L)\cong M_{n'}(L)\cong M_{n'}(L')$.
Taking unit groups yields $\GL_n(L)\cong\GL_{n'}(L')$.
\end{proof}

\section*{AI Declaration}
During the preparation of this work the author used ChatGPT to discuss mathematical ideas and check proofs. After using this tool, the author reviewed and edited the content as needed and takes full responsibility for the content of the published article.

\end{document}